%% file: main.tex
\documentclass[12pt]{article}
\usepackage[utf8]{inputenc}
\usepackage[T1]{fontenc}
\usepackage[english]{babel}
\usepackage{xcolor}
\usepackage[top=2cm, bottom=2cm, left=2cm, right=2cm]{geometry}
\usepackage{layout}
\usepackage{setspace}
\usepackage{charter}
\usepackage{url}
\usepackage{graphicx}
\usepackage{tikz}
\usetikzlibrary{matrix,arrows}
\usepackage{amsmath}
\usepackage{amssymb}
\usepackage{mathrsfs}
\usepackage{amsthm}
\usepackage{hyperref}
\usepackage{float}
\usepackage[width = 1 \textwidth]{caption}
\usepackage[format=plain,
            textfont=it]{caption}
\usepackage{titlesec}
\titleformat{\paragraph}
{\normalfont\normalsize\bfseries}{\theparagraph}{1em}{}
\titlespacing*{\paragraph}
{0pt}{3.25ex plus 1ex minus .2ex}{1.5ex plus .2ex}
\usepackage{enumitem}
\setlist{itemsep = 3 pt}
\usepackage{mathtools}
\usepackage{stmaryrd}

\newcommand{\R}{\mathbb{R}}
\newcommand{\C}{\mathbb{C}}

\newcommand{\Z}{\mathbb{Z}}

\newcommand{\CPP}{\mathbb{CP}^2}

\newcommand{\RPP}{\mathbb{RP}^2}

\makeatletter
\newcommand{\specialcell}[1]{\ifmeasuring@#1\else\omit$\displaystyle#1$\ignorespaces\fi}
\makeatother

\theoremstyle{definition}
\newtheorem{lem}{Lemma}[section]
\newtheorem{prop}{Proposition}[section]
\newtheorem{defin}{Definition}[section]
\newtheorem{nota}{Notation}[section]
\newtheorem{thm}{Theorem}[section]
\newtheorem*{thm*}{Theorem}
\newtheorem{cor}{Corollary}[section]
\newtheorem{rmk}{Remark}[section]
\newtheorem{question}{Question}[section]

\let\oldbibliography\thebibliography
\renewcommand{\thebibliography}[1]{\oldbibliography{#1}
\setlength{\itemsep}{-0pt}} 

\title{Non-primitive combinatorial patchworking of maximal real algebraic plane curves}

\author{ \small Aloïs Demory\\
\small Eberhard Karls Universität Tübingens\\
\small demory@math.uni-tuebingen.de}
\date{\small December 2026}

\begin{document}

\maketitle

\begin{abstract}
    Combinatorial patchworking allows one to obtain a real algebraic plane curve from a triangulation with signed vertices of a certain polygon. The case in which the triangulation used is primitive (or unimodular) is well-understood. We prove that all the isotopy types of maximal plane curves of even degree obtained by combinatorial patchworking can actually be obtained using primitive triangulations.
\end{abstract}

\tableofcontents

\input{intro}

\input{algo}



\newpage
\bibliographystyle{alpha}
\bibliography{biblio}

\end{document}

%% file: intro.tex
\newpage

\section{Introduction}

\subsection{Real algebraic plane curves}

\begin{defin}
    A real algebraic plane curve $C$ of degree $d$ is given by the datum of a homogeneous polynomial $P$ of degree $d$ in $3$ variables with real coefficients up to multiplication by a non-zero real number. The \textit{complex part of} $C$ is the set $\C C := \{ z \in \CPP \; | \; P(z) = 0\}$, while its \textit{real part} is the set $\R C := \{ x \in \RPP \; | \; P(x) = 0\}$. The curve $C$ is said to be non-singular if $P$ and its partial derivatives do not vanish simultaneously at any point of $\C^3 \setminus \{ 0 \}$.
\end{defin}

The complex part of a non-singular real algebraic curve of a given degree $d$ is always homeomorphic to a closed orientable surface of genus $\frac{(d-1)(d-2)}{2}$. The topological properties of the real part, however, are not fixed by the degree.

Every connected component of the real part of a non-singular real algebraic plane curve $C$ is homeomorphic to a circle. A circle can be embedded in $\RPP$ in two different ways: either it realizes a non-contractible loop in $\RPP$ or it bounds a domain homeomorphic to a disk. A connected component of $\R C$ that bounds in $\RPP$ is called an \textit{oval}. Otherwise, it is called a \textit{pseudo-line}. If $d$ is odd, then $\R C$ contains exactly one pseudo-line. It does not contain any if $d$ is even (see e. g. \cite{wilson}).

The study of topology of real algebraic plane curves can be traced back to the foundational works of A. Harnack (\cite{harnack}) and D. Hilbert (\cite{Hilbert1933}) in the second half of the nineteenth century. Harnack and Hilbert investigated two questions whose generalizations are still central to the field nowadays.

\begin{question}
    Let $C$ be a non-singular real algebraic plane curve of a given degree $d$. 
    \begin{itemize}
        \item What are the possible numbers of connected components of $\R C$?
        \item How can these connected components be arranged with respect to each other in $\RPP$, \textit{i. e.} what are the possible topological properties of the pair $(\RPP, \R C)$?
    \end{itemize}
\end{question}

\begin{defin}
    Two non-singular real algebraic curves $C$ and $C'$ of the same degree are said to have the same \textit{isotopy type} if the pairs $(\RPP, \R C)$ and $(\RPP, \R C')$ are homeomorphic.
\end{defin}

The question of the possible numbers of connected components of the real part of a non-singular real algebraic plane curve was completely solved by Harnack.

\begin{thm*}
    \textbf{(Harnack inequality, \cite{harnack})} Let $d$ be a positive integer with reduction modulo $2$ denoted by $\overline d$ and let $C$ be a non-singular real algebraic plane curve of degree $d$. Then
    \begin{equation*}
        \overline d \leq \dim H_0(\R C; \Z/2 \Z) \leq \frac{(d-1)(d-2)}{2}+1.
    \end{equation*}
    Furthermore, any number of connected components satisfying these inequalities can be realized by a non-singular real algebraic plane curve of degree $d$.
\end{thm*}

\begin{defin}
    A non-singular real algebraic curve of degree $d$ is said to be \textit{maximal} if $\R C$ has exactly $\frac{(d-1)(d-2)}{2}+1$ connected components.
\end{defin}

Maximal curves have always retained a particular interest. The first part of Hilbert's sixteenth problem (\cite{hilbert_problems}) asks about the possible arrangements in $\RPP$ of the $11$ ovals of the real part of a maximal real algebraic curve of degree $6$. The generalization of this question has now been answered up to degree $7$ (\cite{viro_deg_7_8}) for plane curves. The solution to this problem and similar ones is classically obtained by exploring two complementary directions:
\begin{itemize}
    \item finding topological restrictions on the arrangements of the connected components of maximal curves of a given degree $d$;
    \item trying to construct maximal curves of degree $d$ realizing all non-prohibited isotopy types.
\end{itemize}
In degree $8$, there remain only $6$ possible arrangements of connected components which are neither prohibited nor constructed (see for example \cite{orevkov_deg_8}). Finding different ways to construct real algebraic curves with prescribed topological properties of the real part and understanding the possibilities and limitations of each construction method is an important part of the work around this problem.

\subsection{Combinatorial patchworking}

\label{subsec_combinatorial_patchworking}

Combinatorial patchworking is a particular case of a construction method introduced by O. Viro in the early 1980s. It allows one to obtain a real algebraic hypersurface in a toric variety, starting from a purely combinatorial datum: a triangulation with integer vertices of a polytope and a distribution of signs on these vertices. It has been used very successfully to construct diverse real algebraic hypersurfaces in projective spaces (see e. g. \cite{itenbergalgo}, \cite{tsurf}, \cite{itenbergviro2007}, \cite{demory_constructions}). We recall the construction method in the case of plane curves.

Let $d$ be a positive integer and let $\Delta_d \subset \R^2$ be the triangle with vertices $(0,0)$, $(d,0)$, $(0,d)$. Let $\tau$ be a rectilinear triangulation with integer vertices of $\Delta_d$. Let $V(\tau)$ be the set of vertices of $\tau$ and let $\sigma: V(\tau) \to \Z /2 \Z$ be a sign distribution on the vertices of $\tau$.

Let $\Delta_d^*$ be the union of the symmetric copies of $\Delta_d$ obtained by applying to $\Delta_d$ all possible compositions of reflections with respect to the coordinate axes of $\R^2$. Extend $\tau$ to a triangulation $\tau^*$ of $\Delta_d^*$ by symmetry. We identify each (closed) quadrant $O$ of $\R^2$ to the element $\overline O$ of $(\Z /2 \Z)^2$ whose $i$-th coordinate is $1$ if and only if the $i$-th coordinate of any point in $\mathring O$ is negative. Let $v \in (\R_{\geq 0})^2$ be an integer point. We denote by $\overline v \in \Z /2 \Z$ the reduction of $v$ modulo $2$, which we call the \textit{parity} of $v$. We call the $O$\textit{-copy of} $v$ and we denote by $O(v)$ the integer point in $O$ that is the image of $v$ under a certain composition of reflections with respect to the coordinates axes. Extend the sign distribution $\sigma$ to a sign distribution $\sigma^*: V(\tau^*) \to \Z / 2 \Z$ by letting
\begin{equation*}
    \sigma^*(O(v)) = \sigma(v) + \overline{v} \cdot \overline O \mod 2.
\end{equation*}
Here, $\overline{v} \cdot \overline O$ is the standard inner product of the vectors $\overline{v}$ and $\overline O$.

If a triangle $t$ of $\tau^*$ has vertices of different signs, consider the line segment whose extremities are the middles of the two edges of $t$ with vertices of opposite signs. Denote by $\Gamma$ the union of all such segments. It is a piecewise-linear curve inside $\Delta_d^*$. 

Now, identify each pair of antipodal points on the boundary of $\Delta_d^*$. We denote by $\widetilde \Delta_d$ (respectively, by $\widetilde \Gamma$) the image of $\Delta_d^*$ (respectively, $\Gamma$) under this identification. Notice that $\widetilde \Delta_d$ is $PL$-homeomorphic to $\RPP$.

The triangulation $\tau$ is said to be \textit{convex} if there exists a piecewise-linear convex function $\nu: \Delta_d \to \R$ such that the domains of linearity of $\nu$ are exactly the triangles of $\tau$.

\begin{thm*}
    \textbf{(see e. g. \cite{viropatchwork})}
    If $\tau$ is convex, then there exists a non-singular real algebraic plane curve $C$ of degree $d$ such that $(\RPP, \R C)$ is homeomorphic to $(\widetilde \Delta_d, \widetilde \Gamma)$.
\end{thm*}

\begin{nota}
    We say that $\widetilde \Gamma$ is maximal if it has $\frac{(d-1)(d-2)}{2}+1$ connected components.
\end{nota}

\subsection{Primitive and non-primitive patchworking}

\begin{defin}
    A triangle of $\tau$ is said to be \textit{primitive} if its euclidean area is equal to $\frac{1}{2}$. The triangulation $\tau$ is said to be primitive if all of its trangles are primitive.
\end{defin}

\begin{rmk}
    The parities of the vertices of a primitive triangle are pairwise distinct.
\end{rmk}

Maximal real algebraic plane curves obtained by combinatorial patchworking from a primitive triangulation are very well studied. Itenberg has proved in \cite{itenbergalgo} that for a large enough degree, not all isotopy types of maximal real algebraic curves can be obtained using primitive combinatorial patchworking. Furthermore, B. Haas has proved that, to construct maximal curves using primitive patchworking, instead of studying primitive triangulations, it was sufficient to study much coarser polygonal decompositions (\cite{haas}). These developments allowed Haas to prove strong restrictions on the possible mutual positions of the ovals of a maximal curve of even degree obtained by primitive combinatorial patchworking. Recently, Haas' theory has also been used to enumerate all the isotopy types of maximal non-singular real algebraic plane curves of degree $8$ and $9$ that can be realized by primitive combinatorial patchworking (\cite{geiselmann_deg_8_9}). The goal of the present text is to prove the following result, which allows one to extend the consequences of Haas' work to non-primitive triangulations.

\begin{thm*}
    \textbf{\ref{main_thm}}
    If $d$ is even and $\widetilde \Gamma$ is maximal, then there exists a primitive triangulation $\tau_{prim}$ and a sign distribution $\sigma_{prim}$ on the vertices of $\tau_{prim}$ such that the patchworked curve obtained by combinatorial patchworking from $(\tau_{prim}, \sigma_{prim})$ has the same isotopy type as $\widetilde \Gamma$.
\end{thm*}

After some preliminaries in Section \ref{sec_prelim}, we generalize to non-primitive triangulations a combinatorial proof of the Harnack inequality for curves obtained by primitive combinatorial patchworking due to Itenberg (\cite{itenbergalgo}) in Section \ref{sec_algo}. We then derive in Section \ref{sec_consequences_of_max} which conditions the maximality of $\widetilde \Gamma$ imposes on the triangles of $\tau$. Finally, we prove Theorem \ref{main_thm} in Section \ref{sec_refinement}.

\subsubsection*{Acknowledgements} I am thankful to I. Itenberg for sharing with me the problem investigated in this paper several years ago and for reminding me of it every once in a while. A. D. is supported by the Walter Benjamin Programme of the Deutsche Forschungsgemeinschaft. No LLM was consulted about any aspect of this work. 

\section{Combinatorial preliminaries}

\label{sec_prelim}

Let $d$, $\tau$, $\tau^*$, $\sigma$, $\sigma^*$, $\widetilde \Delta_d$, $\widetilde \Gamma$ be as in Section \ref{subsec_combinatorial_patchworking}.
To study patchworked curves, we will often rely on the following lemma, which is a reformulation of \cite[Proposition 3.1.]{tsurf}.

\begin{lem}
    \label{lem_linear_algebra}
    Let $v_1$, $v_2$ and $v_3$ be three vertices of $\tau$ of respective parities $\overline v_1$, $\overline v_2$ and $\overline v_3$. The system of equation with variable $O$
    \begin{equation*}
    \begin{cases}
        \sigma^*(O(v_1)) = \sigma^*(O(v_2));\\
        \sigma^*(O(v_1)) \neq \sigma^*(O(v_3)).
    \end{cases}
    \end{equation*}
    has
    \begin{itemize}
        \item one solution if $\overline v_1$, $\overline v_2$ and $\overline v_3$ are all different;
        \item no solution if $\overline v_1 = \overline v_3$ and $\sigma(v_1) = \sigma(v_3)$ or if $\overline v_2 = \overline v_3$ and $\sigma(v_2) = \sigma(v_3)$ or if $\overline v_1 = \overline v_2$ and $\sigma(v_1) \neq \sigma(v_2)$;
        \item $4$ solutions if $\overline v_1 = \overline v_2 = \overline v_3$ and $\sigma(v_1) = \sigma(v_2)$ and $\sigma(v_1) \neq \sigma(v_3)$;
        \item $2$ solutions otherwise.
    \end{itemize}
\end{lem}

\begin{proof}
    Using the definition of $\sigma^*$, we write the equivalent linear system  over $\Z /2 \Z$
    \begin{equation*}
    \begin{cases}
        (\overline v_1+ \overline v_2) \cdot \overline O = \sigma(v_1) + \sigma(v_2);\\
        (\overline v_1+ \overline v_3) \cdot \overline O = 1 + \sigma(v_1) + \sigma(v_3).
    \end{cases}
    \end{equation*}
    
    If $\overline v_1$, $\overline v_2$ and $\overline v_3$ are all different, then $\overline v_1+ \overline v_2 \neq \overline v_1+ \overline v_3$. In this case, the system is of maximal rank, and hence admits a unique solution.

    If $\overline v_1 = \overline v_2 = \overline v_3$, then the system becomes
    \begin{equation*}
    \begin{cases}
        0 = \sigma(v_1) + \sigma(v_2);\\
        0 = 1 + \sigma(v_1) + \sigma(v_3).
    \end{cases}
    \end{equation*}
    It has $4$ solutions if $\sigma(v_1) = \sigma(v_2)$ and $1 + \sigma(v_1) = \sigma(v_3)$ and no solutions otherwise.

    If exactly $2$ of the parities $\overline v_1$, $\overline v_2$, $\overline v_3$ coincide, then the system is of rank one and hence has either $2$ or $0$ solutions. The result now follows from an elementary analysis of the system in each of the three possible cases ($\overline v_1 = \overline v_2$, $\overline v_1 = \overline v_3$ and $\overline v_2 = \overline v_3$). 
\end{proof}

We will also need a few definitions and elementary facts about lattice triangles.

\begin{defin}
    Let $Z \subset \R^2$ be a convex polygone with integer vertices. We denote by $\ell^*(Z)$ the number of integer points lying in the relative interior of $Z$. If $Z$ is a segment, then we call the \textit{integer length of $Z$} the number $\ell^*(Z)+1$.
\end{defin}

\begin{defin}
    Let $k$ be a positive integer. Let $e \subset \R^2$ be a segment with integer extremities. There are exactly two lines $L_1$ and $L_2$ such that
    \begin{enumerate}
        \item $L_1$ and $L_2$ are parallel to $e$;
        \item $L_1$ and $L_2$ contain integer points, but neither $L_1$ nor $L_2$ contains $e$;
        \item the relative interior of any segment with one extremity on $e$ and one extremity on $L_1$ or $L_2$ intersects exactly $k-1$ lines satisfying the two previous conditions.
    \end{enumerate}
   A triangle is a \textit{cone of height $k$ over} $e$ if its vertices are the extremities of $e$ and an integer point belonging to $L_1$ or $L_2$.
\end{defin}

\begin{rmk}
    The area of a cone of height $k$ over $e$ is equal to $\frac{1}{2}k \times (\ell^*(e)+1)$.
\end{rmk}

\begin{lem}
    \label{lem_cone_height_1}
    Let $t$ be a lattice triangle with exactly one edge $e$ that is not of lattice length $1$. If $\ell^*(t) = 0$, then $t$ is a cone of height $1$ over $e$. 
\end{lem}

\begin{proof}
    A cone of height $1$ over $e$ satisfies the desired conditions. Suppose that there is a triangle $t$ that is cone of height $k >1$ over $e$ satisfying the desired conditions. Then the area of $t$ is bigger than the area of a cone of height $1$ over $e$. As we have fixed the number of points in the boundary of the considered triangles to be equal to $\ell^*(e)+3$, there has to be a positive number of integer points in the interior of $t$ by Pick's theorem (\cite{pick_thm}).
\end{proof}

%% file: algo.tex
\section{A combinatorial proof of the Harnack inequality}

\label{sec_algo}

In \cite{itenbergalgo}, Itenberg presents a purely combinatorial proof of the Harnack inequality for curves obtained by combinatorial patchworking from primtive triangulations. Itenberg's proof relies on an algorithmic procedure, whose adaptation to non-primitive triangulations is described in this section.

Let $d$ be an even positive integer and let $\tau$, $\sigma$, $\tau^*$, $\sigma^*$, $\widetilde \Delta_d$ and $\widetilde \Gamma$ be as in Section \ref{subsec_combinatorial_patchworking}.

Let $V_{free} = \{ p \in \mathring \Delta_d \cap \Z^2 \; | \; p \text{ is a vertex of $\tau$ or the middle of an edge of } \tau $ $\text{with extremities}$ $ \text{of opposite signs} \}$.

Let $V_{comp} = \{ p \in \mathring \Delta_d \cap \Z^2 \; | \; p \text{ is the middle of an edge of } \tau \text{ with extremities of the same sign} \}$.

The procedure is as follows.

\textbf{Initialisation step:} Let $t_0$ be the triangle of $\tau$ that contains the integer points $(0,0)$ and $(1,0)$. 
Let $V^{0}_{used}$ be the set of points of $V_{free}$ that are either a vertex of $t_0$ or the middle of an edge of $t_0$. Let $T_{known}^0 := \{ t_0 \}$.

\textbf{Progression step:} Let $i$ be a non-negative integer and suppose that we are given sets $V_{used}^i$ and $T^i_{known}$ such that
\begin{itemize}
    \item $\cup_{t \in T^i_{known}} t$ is connected;
    \item every vertex lying in $\mathring \Delta_d$ of a triangle in $T^i_{known}$ belongs to $V_{used}^i$;
    \item if all the vertices of a triangle $t'$ of $\tau$ belong to $\cup_{t \in T^i_{known}} t$, then $t'$ belongs to $T^i_{known}$.
\end{itemize}
Choose an edge $e_{i+1}$ of a triangle of $T^i_{known}$ such that $e$ is contained in $\partial \cup_{t \in T^i_{known}} t$ but not in $\partial \Delta_d$. This edge is called the \textit{active edge of the step} $i+1$. There is exactly one triangle $t_{i+1}$ of $\tau$ that has $e_{i+1}$ as an edge and that is not in $T^i_{known}$. The triangle $t_{i+1}$ is called the \textit{active triangle of the step} $i+1$. Let $v_{i+1}$ be the vertex of $t_{i+1}$ that does not belong to $e_{i+1}$. This vertex is called the \textit{active vertex of the step} $i+1$.

Take $V^{i+1}_{used}$ to be the union of $V^i_{used}$ with the set containing $v_i$ if $v_i \in V_{free}$, the middle of $e_{i+1}$ if it is in $V_{comp}$ and if $t_{i+1}$ has at least one symmetric copy with vertices of different signs, and the middle of each other edge of $t_{i+1}$ if it is in $V_{free}$. 

Take $T^{i+1}_{known}$ to be the union of $T^i_{known}$ with the set of triangles of $\tau$ that are not in $T^i_{known}$ and whose vertices are in $t_{i+1} \cup \left(\cup_{t \in T^i_{known}} t\right)$.

\textbf{Halting condition:} Let $i_0$ be the smallest positive integer such that all vertices of $\tau$ belong to $\cup_{t \in T^{i_0}_{known}} t$, which implies that all triangles of $\tau$ are in $T_{known}^{i_0}$. We stop the procedure at the $i_0$-th step. Notice that $i_0 \leq \frac{(d+2)(d+1)}{2}-3$, as $\tau$ has at most $\frac{(d+2)(d+1)}{2}$ vertices.

For any integer $i$ such that $0 \leq i \leq i_0$, we denote by $C_i$ the number of connected components of $\widetilde \Delta_d \setminus \widetilde \Gamma$ that intersect the union of the symmetric copies of $\bigcup_{t \in T^i_{known}}t$.

\begin{lem}
    \label{lem_initialisation}
    We have $C_0 \leq \# V^0_{used} + 2$.
\end{lem}

\begin{figure}[H]
    \centering
    \includegraphics[scale=0.42]{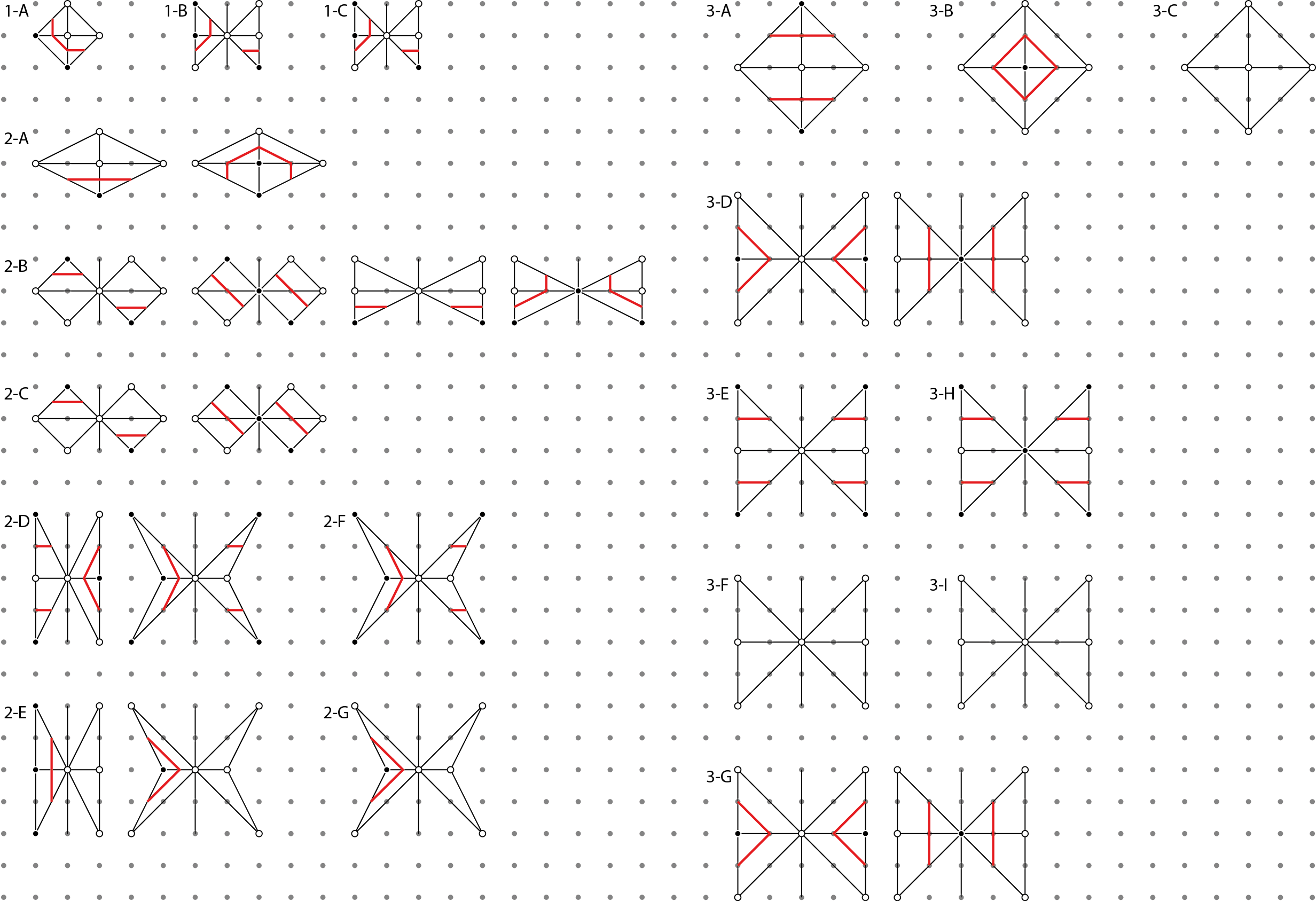}
    \caption{Companion figure to the proof of Lemma \ref{lem_initialisation}. The colors of the vertices represent their signs. The patchworked curve is depicted in red. The grey dots suggest the lattice.}
    \label{figure-init}
\end{figure}

\begin{proof}
    First, notice that $C_0$ is less than or equal to the number $\overline{C}_0$ of connected components of the intersection of $\widetilde{\Delta_d} \setminus \widetilde{\Gamma}$ with the union of the symmetric copies of $t_0$. The latter number depends only on
    \begin{itemize}
        \item the parities of the vertices of $t_0$;
        \item the number of edges of $t_0$ that are contained in $\partial \Delta_d$ and the parity of the integer length of these edges;
        \item the number of vertices of $t_0$ that lie on $\partial \Delta_d$ (either $2$ or $3$);
        \item the signs of the vertices of $t_0$.
    \end{itemize}
    We describe all possible cases. Cases whose label begin with 1- (respectively, 2-, 3-) correspond to triangles with $0$ (respectively, $1$, $3$) edges of even integer length. The cases whose label begins with 1- are covered in \cite{itenbergalgo}. All cases are represented in Figure \ref{figure-init}, with the same labels as below. When giving the parities of the vertices, we always write first the parities of the vertices of $t_0$ that are contained in the line $\{ y=0 \}$. When the signs of the vertices are not mentioned, it means that they do not matter (when relevant, different distributions of signs are represented in the corresponding item of Figure \ref{figure-init}).

    \textbf{Case 1-A:} the parities of the vertices of $t_0$ are $(0,0)$, $(1,0)$, $(0,1)$ and two of the edges of $t_0$ lie in $\partial \Delta_d$. Then $\overline C_0 = 2$ and $\# V^0_{used} = 0$.

    \textbf{Case 1-B:} the parities of the vertices of $t_0$ are $(0,0)$, $(1,0)$, $(0,1)$ or $(0,0)$, $(1,0)$ and $(1,1)$, exactly one edge of $t_0$ lies in $\partial \Delta_d$ and $t_0$ has one vertex not on $\partial \Delta_d$.
    Then $\overline C_0 = 3$ and $\# V^0_{used} = 1$. On Item 1-B of Figure \ref{figure-init}, only the subcase in which the parities of the points are $(0,0)$, $(1,0)$ and $(1,1)$ is represented. The subcase in which the parities of the vertices of $t_0$ are $(0,0)$, $(1,0)$, $(0,1)$ is similar.

    \textbf{Case 1-C:} the parities of the vertices of $t_0$ are $(0,0)$, $(1,0)$ and $(1,1)$, exactly one edge of $t_0$ lies in $\partial \Delta_d$ and all vertices of $t_0$ lie on $\partial \Delta_d$.
    Then $\overline C_0 = 2$ and $\# V^0_{used} = 0$. On item 1-C of Figure \ref{figure-init}, one must take into account that antipodal copies of the vertex of parity $(1,1)$ are identified.

    \textbf{Case 2-A:} the parities of the vertices of $t_0$ are $(0,0)$, $(1,0)$, $(0,0)$ or $(0,0)$, $(0,0)$, $(0,1)$ and two edges of $t_0$ lie in $\partial \Delta_d$.
    Then $\overline C_0 = 2$ and $\# V^0_{used} = 0$. Item 2-A of Figure \ref{figure-init} only covers the subcase in which the parities are $(0,0)$, $(0,0)$, $(0,1)$. The other subcase is entirely analogous.

    \textbf{Case 2-B:} the parities of the vertices of $t_0$ are $(0,0)$, $(0,0)$, $(1,1)$ or $(0,0)$, $(0,0)$, $(0,1)$, exactly one edge of $t_0$ lies in $\partial \Delta_d$ and $t_0$ has one vertex not lying on $\partial \Delta_d$.
    Then $\overline C_0 = 3$ and $\# V^0_{used} = 1$.

    \textbf{Cas 2-C:} the parities of the vertices of $t_0$ are $(0,0)$, $(0,0)$, $(1,1)$, exactly one edge of $t_0$ lies in $\partial \Delta_d$ and all vertices of $t_0$ lie on $\partial \Delta_d$.
    Then $\overline C_0 = 2$ and $\# V^0_{used} = 0$. On item 2-C of Figure \ref{figure-init}, one must take into account the fact that antipodal copies of the vertex of parity $(1,1)$ are identified.
    
    \textbf{Case 2-D:} the parities of the vertices of $t_0$ are $(0,0)$, $(1,0)$, $(1,0)$ or $(0,0)$, $(1,0)$, $(0,0)$, exactly one edge of $t_0$ is contained in $\partial \Delta_d$, one vertex of $t_0$ does not lie on $\partial \Delta_d$, the extremities of the edge of even integer length of $t_0$ bear opposite signs.
    Then $\overline C_0 = 4$ and $\# V^0_{used} = 2$.

    \textbf{Case 2-E:} the parities of the vertices of $t_0$ are $(0,0)$, $(1,0)$, $(1,0)$ or $(0,0)$, $(1,0)$, $(0,0)$, exactly one edge of $t_0$ is contained in $\partial \Delta_d$, one vertex of $t_0$ does not lie on $\partial \Delta_d$, the extremities of the edge of even integer length of $t_0$ bear the same sign.
    Then $\overline C_0 = 2$ and $\# V^0_{used} = 1$.

    \textbf{Case 2-F:} the parities of the vertices of $t_0$ are $(0,0)$, $(1,0)$, $(0,0)$, exactly one edge of $t_0$ is contained in $\partial \Delta_d$, all vertices of $t_0$ lie on $\partial \Delta_d$, the extremities of the edge of even integer length of $t_0$ bear opposite signs.
    Then $\overline C_0 = 2$ and $\# V^0_{used} = 1$.

    \textbf{Case 2-G:} the parities of the vertices of $t_0$ are $(0,0)$, $(1,0)$, $(0,0)$, exactly one edge of $t_0$ is contained in $\partial \Delta_d$, all vertices of $t_0$ lie on $\partial \Delta_d$, the extremities of the edge of even integer length of $t_0$ bear the same sign.
    Then $\overline C_0 = 2$ and $\# V^0_{used} = 0$.

    \textbf{Case 3-A:} All vertices of $t_0$ have parity $(0,0)$, two edges of $t_0$ are contained in $\partial \Delta_d$ and the vertices that are different from $(0,0)$ bear different signs.
    Then $\overline C_0 = 3$ and $\# V^0_{used} = 1$.

    \textbf{Case 3-B:} All vertices of $t_0$ have parity $(0,0)$, two edges of $t_0$ are contained in $\partial \Delta_d$ and the vertices that are different from $(0,0)$ bear the same sign, which is opposite to the sign of $(0,0)$.
    Then $\overline C_0 = 2$ and $\# V^0_{used} = 0$.

    \textbf{Case 3-C:} All vertices of $t_0$ have parity $(0,0)$, two edges of $t_0$ are contained in $\partial \Delta_d$ and all the vertices of $t_0$ bear the same sign
    Then $\overline C_0 = 1$ and $\# V^0_{used} = 0$.

    \textbf{Case 3-D:} All vertices of $t_0$ have parity $(0,0)$, exactly one edge of $t_0$ is contained in $\partial \Delta_d$, one vertex of $t_0$ does not lie in $\partial \Delta_d$, this vertex bears the same sign as another vertex of $t_0$.
    Then $\overline C_0 = 3$ and $\# V^0_{used} = 2$.

    \textbf{Case 3-E:} All vertices of $t_0$ have parity $(0,0)$, exactly one edge of $t_0$ is contained in $\partial \Delta_d$, one vertex of $t_0$ does not lie in $\partial \Delta_d$ and this vertex bears the sign opposite to the sign of the two other vertices
    Then $\overline C_0 = 5$ and $\# V^0_{used} = 3$.

    \textbf{Case 3-F:} All vertices of $t_0$ have parity $(0,0)$, exactly one edge of $t_0$ is contained in $\partial \Delta_d$, one vertex of $t_0$ does not lie in $\partial \Delta_d$ and all vertices of $t_0$ bear the same sign.
    Then $\overline C_0 = 1$ and $\# V^0_{used} = 1$.

    \textbf{Case 3-G:} All vertices of $t_0$ have parity $(0,0)$, exactly one edge of $t_0$ is contained in $\partial \Delta_d$, all vertices of $\Delta_d$ lie in $\partial \Delta_d$, the vertex that is not on the horizontal coordinate axis bears the same sign as another vertex of $t_0$.
    Then $\overline C_0 = 3$ or $2$ and $\# V^0_{used} = 1$. There are $2$ connected components only if the vertex that does not lie on the horizontal coordinate axis bears the sign opposite to the sign of $(0,0)$.

    \textbf{Case 3-H:} All vertices of $t_0$ have parity $(0,0)$, exactly one edge of $t_0$ is contained in $\partial \Delta_d$, all vertices of $t_0$ lie in $\partial \Delta_d$ and the vertex of $t_0$ which does not lie on the horizontal coordinate axis bears the sign opposite to the sign of the two other vertices.
    Then $\overline C_0 = 3$ and $\# V^0_{used} = 2$.

    \textbf{Case 3-I:} All vertices of $t_0$ have parity $(0,0)$, exactly one edge of $t_0$ is contained in $\partial \Delta_d$, all vertices of $t_0$ lie in $\partial \Delta_d$ and all vertices of $t_0$ bear the same sign.
    Then $\overline C_0 = 1$ and $\# V^0_{used} = 0$.
\end{proof}

\begin{lem}
    \label{lem_prog_step}
    Let $i$ be an integer such that $0 < i \leq i_0$. Then $C_i - C_{i-1} \leq\# V_{used}^i - \#V_{used}^{i-1}$.
\end{lem}

\begin{proof}
    Let $O$ be a quadrant. If the $O$-copy of the active vertex of the $i$-th step $v_i$ bears the same sign as the $O$-copy of one of the extremities of the active edge $e_i$, then both these points lie in the same connected component of $\widetilde \Delta_d \setminus \widetilde \Gamma$. Hence, to find an upper bound on $C_i - C_{i-1}$, we use Lemma \ref{lem_linear_algebra} to determine in how many quadrants the copy of $v_i$ bears the sign opposite to the copies of the extremities of $e_i$.

    Again, we study the possible cases, depending on
    \begin{itemize}
        \item which vertices of the active triangle are of the same parity;
        \item wether $v_i$ and its adjacent edges are contained in $\partial \Delta_d$.
    \end{itemize}

    \textbf{Case A:} the parities of the vertices of $t_i$ are all different.

    This case is treated in \cite{itenbergalgo}. If $v_i$ does not lie in $\partial \Delta_d$, then $C_i \leq C_{i-1}+1$ and $\# V_{used}^i = \# V_{used}^{i-1} +1$.

    If $v_i$ lies on $\partial \Delta_d$, then $C_i = C_{i-1}$. Furthermore, $\# V_{used}^i = \# V_{used}^{i-1}$.

    \textbf{Case B:} $v_i$ has the same parity and the same sign as at least one other vertex of $t_i$ or the extremities of $e_i$ have the same parity but different signs.

    In this case, by Lemma \ref{lem_linear_algebra}, there exists no quadrant $O$ in which the $O$-copy of $v_i$ bears the sign opposite to the sign of the $O$-copies of the extremities of $e$. Hence $C_i = C_{i-1}$. Furthermore, we have $\# V_{used}^i \geq \# V_{used}^{i-1}$ by construction (and even $\# V_{used}^i > \# V_{used}^{i-1}$ if $v_i$ lies in $\mathring \Delta_d$).

    \textbf{Case C:} $v_i$ has the same parity as exactly one other vertex of $t_i$, but not the same sign.

    If $v_i$ does not lie in $\partial \Delta_d$, then $\#V_{used}^i = \# V_{used}^{i-1}+2$. By Lemma \ref{lem_linear_algebra}, there exist exactly two quadrants $O_1$ and $O_2$ such that the $O_1$-copy (respectively, the $O_2$-copy) of $v_i$ bears the sign opposite to the sign of the $O_1$-copies (respectively, $O_2$-copies) of the extremities of $e_i$. This means that $C_i \leq C_{i-1}+2$.

    If $v_i$ is contained in $\partial \Delta_d$ but the edge of even integer length of $t_i$ is not, then $\#V_{used}^i = \# V_{used}^{i-1}+1$. By Lemma \ref{lem_linear_algebra}, there exist exactly two quadrants $O_1$ and $O_2$ such that the $O_1$-copy (respectively, the $O_2$-copy) of $v_i$ bears the sign opposite to the sign of the $O_1$-copies (respectively, $O_2$-copies) of the extremities of $e_i$. As $v_i \in \partial \Delta_d$, the $O_1$- and $O_2$-copy of $v_i$ might be the same point. In that case, $C_i \leq C_{i-1}+1$. Otherwise, $C_i = C_{i-1}$.

    If $v_i$ and the edge $e$ of even integer length of $t_i$ are contained in $\partial \Delta_d$, then $\#V_{used}^i = \# V_{used}^{i-1}$. Let $v$ be the extremity of $e_i$ that does not belong to $e$. The parity of $v$ is different from the parities of all integer points that lie on the line that contains $e$. Let $O_1$ and $O_2$ be two quadrants such that the $O_1$- and $O_2$-copy of $e$ are identified. Then the $O_1$- and $O_2$-copy of $v$ bear different signs. Hence $C_i = C_{i-1}$.

    \textbf{Case E}: the extremities of $e_i$ have the same parity and the same sign and $v_i$ has a different parity.

    If $v_i$ does not lie on $\partial \Delta_d$, then $\# V_{used}^i= \# V_{used}^{i-1}+2$. By Lemma \ref{lem_linear_algebra}, there exist exactly two quadrants $O_1$ and $O_2$ such that the $O_1$-copy (respectively, the $O_2$-copy) of $v_i$ bears the sign opposite to the sign of the $O_1$-copies (respectively, $O_2$-copies) of the extremities of $e_i$. This means that $C_i \leq C_{i-1}+2$. 

    If $v_i$ lies on $\partial \Delta_d$, then $V_{used}^i= \# V_{used}^{i-1}+1$. There exist exactly two quadrants $O_1$ and $O_2$ such that the $O_1$-copy (respectively, the $O_2$-copy) of $v_i$ bears the sign opposite to the sign of the $O_1$-copies (respectively, $O_2$-copies) of the extremities of $e_i$. As $v_i \in \partial \Delta_d$, the $O_1$- and $O_2$-copy of $v_i$ might be the same point. In that case, $C_i \leq C_{i-1}+1$. Otherwise, $C_i = C_{i-1}$.

    \textbf{Case F:} All the vertices of $t_i$ have the same parity, $v_i$ bears the sign opposite to the sign of the extremities of $e_i$. This means that in every quadrant $O$, the $O$-copy of $v_i$ bears the sign opposite to the sign of the $O$-copies of the vertices of $e_i$.

    If $v_i$ does not lie in $\partial \Delta_d$, then $\# V_{used}^i = V_{used}^{i-1}+4$ and $C_i \leq C_{i-1}+4$.

    If $v_i$ lies in $\partial \Delta_d$ but $v_i$ does not belong to the set $\{(0,0), (d,0), (0,d) \}$, then $\# V_{used}^i \geq V_{used}^{i-1}+2$ and $C_i \leq C_{i-1}+2$. More precisely, $\# V_{used}^i = V_{used}^{i-1}+2$ if and only if one of the edges of $t_i$ is contained in $\partial \Delta_d$.

    If $v_i \in \{(0,0), (d,0), (0,d) \}$, then $\# V_{used}^i \geq V_{used}^{i-1}+1$ and $C_i \leq C_{i-1}+1$. More precisely, $\# V_{used}^i = V_{used}^{i-1}+1$ (respectively, $\# V_{used}^i = V_{used}^{i-1}+2$) if and only if two edges (respectively, exactly one edge) of $t_i$ are contained in $\partial \Delta_d$.
\end{proof}

\begin{rmk}
    \label{rmk_unique_point}
    For any integer $i$ such that $0 < i\leq i_0$, if $C_i - C_{i-1} = \#V^i_{used} - \#V_{used}^{i-1}$, then there are exactly $\#V^i_{used} - \#V_{used}^{i-1}$ symmetric copies of the vertex $v_i$ (up to identification of antipodal points on the boundary of $\Delta_d^*$) that are the unique copy of a vertex of $\tau$ in $V^i_{used}$ to lie in the connected component of $\widetilde \Delta_d \setminus \widetilde \Gamma$ in which it is contained.
\end{rmk}

\begin{cor}
    \label{cor_harnack}
    \textbf{(Harnack inequality)}
    The curve $\widetilde \Gamma$ has at most $\frac{(d-1)(d-2)}{2}+1$ connected components. Furthermore, if it has the maximal number of connected components, then $C_0 = \# V^0_{used}+2$ and for any integer $i$ such that $0 < i \leq i_0$, one has $C_i - C_{i-1} = \#V^i_{used} - \#V_{used}^{i-1}$ and one has $V_{used}^{i_0} = \mathring \Delta_d \cap \Z^2$.
\end{cor}

\begin{proof}
    Recall that every connected component of $\widetilde \Gamma$ bounds a domain homeomorphic to a disk in $\widetilde \Delta_d$. Hence the number of connected components of $\widetilde \Gamma$ is equal to the number of connected components of its complement minus one.
    By Lemmas \ref{lem_initialisation} and \ref{lem_prog_step} and the fact that $\mathring \Delta_d$ contains exactly $\frac{(d-1)(d-2)}{2}$ integer points, we obtain that $\widetilde \Delta_d \setminus \widetilde \Gamma$ has at most $\frac{(d-1)(d-2)}{2}+2$ connected components. This finishes the proof.
\end{proof}

\begin{rmk}
    This proof is valid even if $\tau$ is not a convex triangulation.
\end{rmk}

\section{Consequences of maximality}

\label{sec_consequences_of_max}

We retain the notations of the previous section. In particular, we still assume $d$ to be an even positive integer.

\begin{lem}
    \label{lem_obvious_restriction}
    If $\widetilde{\Gamma}$ is maximal, then 
    \begin{itemize}
        \item any triangle t of $\tau$ satisfies $\ell^*(t) = 0$;
        \item any edge $e$ of $\tau$ whose relative interior lies in $\mathring \Delta_d$ satisfies $\ell^*(e) \leq 1$.
    \end{itemize}
\end{lem}

\begin{proof}
    A point in the interior of $\Delta_d$ lying in the interior of a triangle of $\tau$ or in the relative interior but not it the middle of an edge of $\tau$ whose relative interior is contained in $\mathring \Delta_d$ is not in $V_{free} \cup V_{comp}$. Hence $\# V_{used}^{i_0} \leq \# V_{free} + \# V_{comp} < \frac{(d-1)(d-2)}{2}$, which means that $\widetilde \Gamma$ is not maximal by Corollary \ref{cor_harnack}.
\end{proof}


\begin{prop}
    \label{prop_even_unisign_edge_separates}
    Suppose that $\widetilde{\Gamma}$ is maximal and let $e$ be an edge of $\tau$ whose relative interior lies in the interior of $\Delta_d$, such that $\ell^*(e) = 1$ and whose extremities are of the same sign. Then the extremities of $e$ lie on $\partial \Delta_d$.
\end{prop}

\begin{proof}
    Denote by $v_1$ and $v_2$ the extremities of $e$ and suppose that $v_1$ lies in the interior of $\Delta_d$.
    Denote by $i_1$ (respectively, $i_2$) the step of the combinatorial procedure from Section \ref{sec_algo} for which $v_1$ (respectively, $v_2$) is the active vertex. If $v_1$ (respectively, $v_2$) is not the active vertex of a progression step, we put $i_1=0$ (respectively, $i_2 = 0$).

    \textbf{Case A: $\mathbf{i_1 = i_2 = 0}$.} 
    
    If $i_1 = i_2 = 0$, then we do not have $C_0 = \# V_{used}^0 + 2$ (the situation corresponds to one of the cases labeled 2-E, 3-D, 3-F on Figure \ref{figure-init} and in the proof of Lemma \ref{lem_initialisation}). This is a contradiction with Corollary \ref{cor_harnack}.

    \textbf{Case B: $\mathbf{i_2 \neq 0}$ and $\mathbf{i_1 = 0}$ and $\mathbf{v_2 \in \partial \Delta_d}$.}
    
    As the initialization step of the procedure must satisfy $C_0 = \#V_{used}^0+2$, there are symmetric copies of $v_1$ in at least $3$ different connected components of the complement of $\widetilde \Gamma$ (this situation corresponds to the cases labeled 1-B, 2-B, 2-D, 3-E on Figure \ref{figure-init} and in the proof of Lemma \ref{lem_initialisation}).
    On the other hand, the four symmetric copies of $[v_1,v_2]$ have extremities of the same sign. As $v_2 \in \partial \Delta_d$, this means that the four symmetric copies of $v_1$ lie in at most $2$ different connected components of $\widetilde \Delta_d \setminus \widetilde \Gamma$. We reach a contradiction.

    \textbf{Case C: $\mathbf{i_2 \neq 0}$ and $\mathbf{i_1 = 0}$ and $\mathbf{v_2 \in \mathring \Delta_d}$.}

    Since $\widetilde \Gamma$ is maximal, by Remark \ref{rmk_unique_point}, there exists a symmetric copy $v^*_2$ of $v_2$ and a connected component $\mathcal C$ of the complement of $\widetilde \Gamma$ such that $v^*_2$ is the unique integer point in $\mathcal C$ that is a copy of a vertex of $\tau$ in $V_{used}^{i_2}$.
    But as all copies of the segment $[v_1, v_2]$ have extremities of the same sign, each symmetric copy of $v_2$ lies in the same connected component of $\widetilde \Delta_d \setminus \widetilde \Gamma$ as a symmetric copy of $v_1$. This is a contradiction.

    \textbf{Case D: $\mathbf{i_1 \neq 0}$ and $\mathbf{v_2 \in \partial \Delta_d}$.}

    Since $\widetilde \Gamma$ is maximal, by Remark \ref{rmk_unique_point}, there exists a symmetric copy $v^*_1$ of $v_1$ and a connected component $\mathcal C$ of the complement of $\widetilde \Gamma$ such that $v^*_1$ is the unique integer point in $\mathcal C$ that is a copy of a vertex of $\tau$ in $V_{used}^{i_1}$. But as all copies of the segment $[v_1, v_2]$ have extremities of the same sign, each symmetric copy of $v_1$ lies in the same connected component of the complement of $\widetilde \Gamma$ as at least one other copy of $v_1$. We obtain a contradiction.

    \textbf{Case E: $\mathbf{i_1 \neq 0}$ and $\mathbf{v_2 \in \mathring \Delta_d}$ and $\mathbf{i_2 > i_1}$.}

    Since $\widetilde \Gamma$ is maximal, by Remark \ref{rmk_unique_point}, there exists a symmetric copy $v^*_2$ of $v_2$ and a connected component $\mathcal C$ of the complement of $\widetilde \Gamma$ such that $v^*_2$ is the unique integer point in $\mathcal C$ that is a copy of a vertex of $\tau$ in $V_{used}^{i_2}$. But as all the symmetric copies of $[v_1, v_2]$ have extremities of the same sign, each symmetric copy of $v_2$ lies in the same connected component of the complement of $\widetilde \Gamma$ as at least one copy of $v_1$, a contradiction.

    \textbf{Case F: $\mathbf{i_1 \neq 0}$ and $\mathbf{v_2 \in \mathring \Delta_d}$ and $\mathbf{i_1 > i_2}$}
    This last case is symmetrical to Case E.

    We conclude that $v_1$ cannot lie in $\mathring \Delta_d$.
\end{proof}

\begin{rmk}
    \label{rmk_parity_extr_even_sep_edge}
    Hence, both extremities of an edge of $\tau$ whose relative interior lies in $\mathring \Delta_d$, such that $\ell^*(e) = 1$ and whose extremities are of the same sign must be of parity $(0,0)$.
\end{rmk}

\begin{lem}
    \label{lem_maximal_implies_maximal_in_zones}
    Suppose that $\widetilde \Gamma$ is maximal. Let $e_1$, ..., $e_n$ be the edges of $\tau$ such that for any integer $j$ such that $1 \leq j \leq n$, the relative interior of $e_j$ lies in $\mathring \Delta_d$ and $\ell^*(e_j) = 1$ and the extremities of $e_j$ bear the same sign. Then $e_1$, ..., $e_n$ split $\Delta_d$ into $n+1$ convex polygons $Z_1$, ..., $Z_{n+1}$. Furthermore, for any integer $j$ such that $1 \leq j \leq n+1$, the intersection of $\widetilde \Gamma$ with the he union of the symmetric copies of $Z_j$ consists of exactly $\ell^*(Z_j) +1$ connected components of $\widetilde \Gamma$.
\end{lem}

\begin{proof}
    The splitting assertion is a direct consequence of Proposition \ref{prop_even_unisign_edge_separates}. Let $j \in \{1,...,n+1 \}$. Let $\tau'$ be the triangulation of $\Delta_d$ obtained from $\tau$ by deleting all triangles of $\tau$ that are contained in $Z_k$ and replacing them by a triangulation $Z_k$ whose only vertices are the vertices of $Z_k$ for any $k \neq j$. Let $\sigma'$ be the sign distribution on the vertices of $\tau'$ which is equal to $\sigma$ on any vertex of $\tau'$ contained in $Z_j$ and such that all the vertices of $Z_j$ for $j \neq i$ bear the same sign. 
    The PL-curve obtained by combinatorial patchworking from the datum $(\tau', \sigma')$ is a union of connected components of $\widetilde \Gamma$.
    
    Applying a slightly modified version of the procedure described in Section \ref{sec_algo} to the patchworking datum $(\tau', \sigma')$ shows that there are at most $\ell^*(Z_j)+1$ connected components of $\widetilde \Gamma$ lying inside the union of the symmetric copies of $Z_j$. We retain the notations from Section \ref{sec_algo}.

    One of the points $(0,0)$, $(d,0)$, $(0,d)$ does not lie in $Z_j$. Up to replacing the segment adjacent to $(0,0)$ by a segment adjacent $(d,0)$ or $(0,d)$ and contained in $\partial \Delta_d$ in the definition of the initialization step, we can choose the triangle involved in the initialization such that $C_0 = 1$ and $\#V_{used}^0 =0$. We choose the active vertices of each step of the algorithm such that there is only one of the boundary segments of $Z_j$ that is the active edge of a progression step whose active vertex is an integer point lying in $Z_j$. This is possible because $Z_j$ is connected. Notice that for any positive integer $i \leq i_0$, one has $C_i > C_{i-1}$ only if the active edge $e_i$ and the active vertex $v_i$ lie in $Z_j$.

    Under these conditions, the set $V_{used}^{i_0}$ can only contain:
    \begin{itemize}
        \item the integer points that lie in the interior of $Z_j$;
        \item the middle of exactly one boundary segment of $Z_j$.
    \end{itemize}
    Hence $\# V_{used}^{i_0} \leq \ell^*(Z_j)+1$. As $C_0=1$, we obtain that the number of connected components of the complement of the curve is at most $\ell^*(Z_i)+2$, which means that the curve itself has at most $\ell^*(Z_j)+1$ connected components.
    
    The result now follows from the fact that $\frac{(d-1)(d-2)}{2} = \ell^*(\Delta_d) = n +\sum_{j=1}^{n+1} \ell^*(Z_j)$.
\end{proof}

\begin{cor}
    \label{cor_types_of_triangles}
    If $\widetilde \Gamma$ is maximal, then each triangle of $\tau$ belongs to exactly one of the following families:
    \begin{itemize}
        \item primitive triangles;
        \item triangles which are a cone of height $1$ over an edge of integer length $2$ whose relative interior lies in $\mathring \Delta_d$;
        \item dilations by $2$ of primitive triangles (\textit{i. e.} triangles with three edges of integer length $2$ and no interior integer point) with vertices of different signs;
        \item triangles that are a cone of height one over one of their edges, which is of integer length greater than $1$ and which is contained in $\partial \Delta_d$.
    \end{itemize}
\end{cor}

\begin{proof}
    Let $t$ be a triangle of $\tau$. Suppose that $t$ has one edge of integer length greater than $2$ and one edge of integer length greater than or equal to $2$. Then there is at least one integer point in the interior of $t$. This is not possible by Lemma \ref{lem_obvious_restriction}.

    Hence, if $t$ has one edge $e$ of length greater than $2$, then its other edges are of integer length $1$. By Lemma \ref{lem_cone_height_1}, $t$ is a cone of height $1$ over $e$, otherwise $t$ would contain integer points in its interior. Furthermore, $e$ lies in $\partial \Delta_d$ by  Lemma \ref{lem_obvious_restriction}.
    
    Moreover, if $t$ has one edge of integer length $2$, then either both other edges of $t$ are of integer lengths $1$ or both other edges of $t$ are of integer length $2$. In the first case, by Lemma \ref{lem_cone_height_1}, $t$ is a cone of height $1$ over its edge of length $2$. In the second case, then the vertices of $t$ cannot all bear the same sign, because otherwise it would contradict Lemma \ref{lem_maximal_implies_maximal_in_zones}, as $\widetilde \Gamma$ would not intersect the union of the symmetric copies of $t$.
\end{proof}

\section{Refining triangulations while preserving isotopy type}

\label{sec_refinement}

\begin{lem}
    \label{lem_easy_refinement}
    Suppose that $\widetilde \Gamma$ is maximal. Then there exists a triangulation $\tau'$ and a sign distribution $\sigma'$ on the vertices of $\tau'$ such that
    \begin{itemize}
        \item $\tau'$ does not contain any edge of integer length greater than $2$;
        \item if $\tau'$ contains an edge of integer length $2$, then its relative interior lies in $\mathring \Delta_d$ and its extremities have the same sign;
        \item the curve obtained by combinatorial patchworking from the datum $(\tau', \sigma')$ has the same isotopy type as $\widetilde \Gamma$.
    \end{itemize}
\end{lem}

\begin{figure}[H]
    \centering
    \includegraphics[scale=0.75]{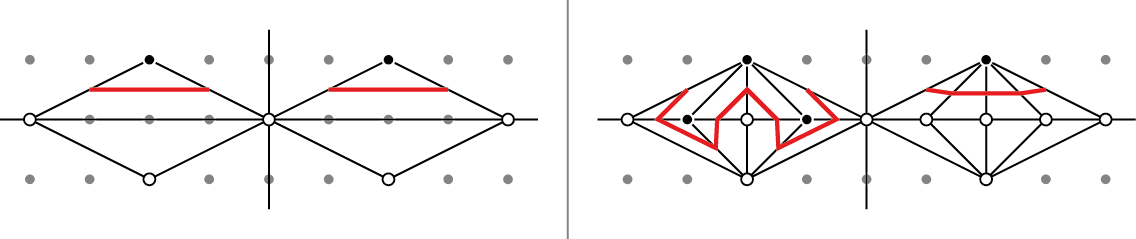}
    \caption{On the left, the four symmetric copies of a triangle with an edge of integer length $4$ lying in $\partial \Delta_d$. On the right, the copies of the same triangle after subdivision into primitive triangles, as in the proof of Lemma \ref{lem_easy_refinement}. The colors of the vertices represent their signs. The patchworked curve is depicted in red. The grey dots suggest the lattice.}
    \label{figure_subdivision_on_boundary}
\end{figure}

\begin{figure}[H]
    \centering
    \includegraphics[scale=0.75]{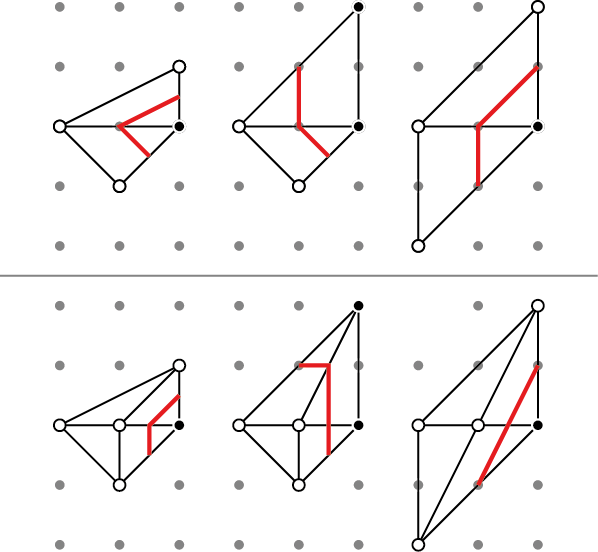}
    \caption{In the top half, three edges of integer length $2$ with vertices of opposite signes and the triangles that contain them. In the bottom half, the subdivision of those triangles as in the proof of Lemma \ref{lem_easy_refinement}. The patchworked curve is depicted in red. The grey dots suggest the lattice.}
    \label{figure-subdivision_signes_opp}
\end{figure}

\begin{proof}
    Let $e$ be an edge of $\tau$ of integer length at least $2$ and contained in $\partial \Delta_d$. The only triangle $t$ of $\tau$ that contains $e$ is a cone of height $1$ over $e$ by Corollary \ref{cor_types_of_triangles}. Subdividing $t$ into primitive triangles in the only possible way and assigning any sign to the newly added vertices does not change the isotopy type of the patchworked curve. An example is represented on Figure \ref{figure_subdivision_on_boundary}.

    Let $e$ be an edge of $\tau$ of integer length $2$, whose relative interior is contained in $\mathring \Delta_d$ and whose vertices bear opposite signs. The edge $e$ is contained in two triangles $t_1$ and $t_2$, each of which is either a cone of height $1$ over $e$ or a triangle with three edges of integer length $2$ by Corollary \ref{cor_types_of_triangles}. Subdividing $t_1$ and $t_2$ by adding the edges whose extremities are the middle of $e$ and the vertex of $t_1$ (respectively, $t_2$) that does not lie on $e$ and assigning any sign to the middle of $e$ does not change the isotopy type of the patchworked curve. Some examples are represented on Figure \ref{figure-subdivision_signes_opp}.
    
    By repeatedly using the two elementary refinement processes desribed above, one obtains from $(\tau, \sigma)$ a suitable datum $(\tau',\sigma')$.
\end{proof}

\begin{thm}
    \label{main_thm}
    If $\widetilde \Gamma$ is maximal, then there exists a primitive triangulation $\tau_{prim}$ and a sign distribution $\sigma_{prim}$ on the vertices of $\tau_{prim}$ such that the curve obtained by combinatorial patchworking from $(\tau_{prim}, \sigma_{prim})$ has the same isotopy type as $\widetilde \Gamma$.
\end{thm}

\begin{figure}[H]
    \centering
    \includegraphics[scale=0.8]{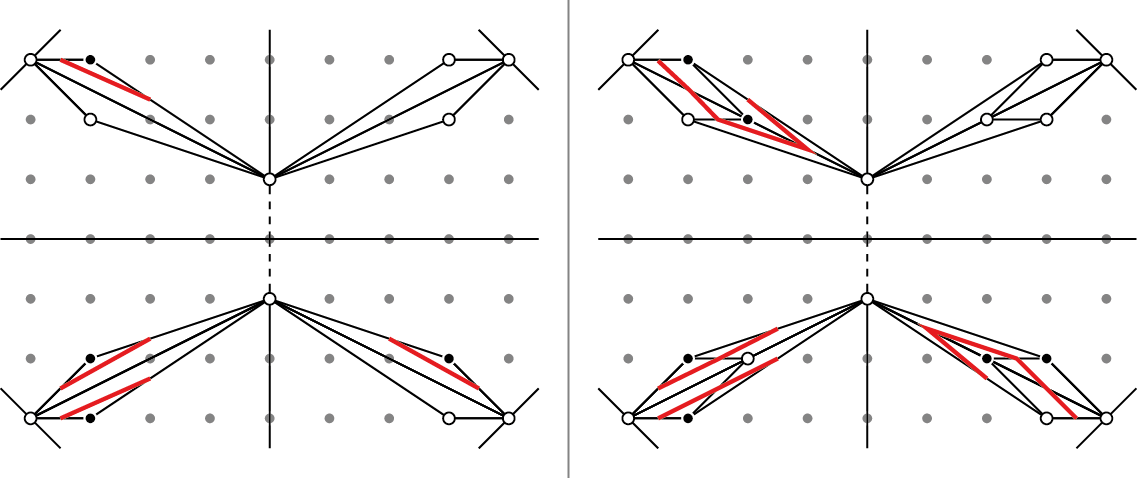}
    
    \caption{On the left, the four symmetric copies of the two triangles $t_1$ and $t_2$ adjacent to an edge $e$ of integer length $2$ with vertices of the same sign both lying on $\partial \Delta_d$. The vertices of $t_1$ and $t_2$ that do not lie on $e$ have different parities, as in Case A of the proof of Theorem \ref{main_thm}. On the right, the four copies of the same triangles after subdivision into primitive triangles, as in the proof of Theorem \ref{main_thm}. The colors of the vertices represent their signs. The patchworked curve is depicted in red. The grey dots suggest the lattice.}
    \label{figure_case_a_main_thm}
\end{figure}

\begin{proof}
    Using Corollay \ref{cor_types_of_triangles} and Lemma \ref{lem_easy_refinement}, we can assume that the only non-primitive triangles of $\tau$ are cones of height $1$ over edges of length $2$ whose relative interior lies in $\mathring \Delta_d$ and with extremities of the same sign lying in $\partial \Delta_d$. Let $e$ be such an edge. It is contained in exactly $2$ triangles $t_1$ and $t_2$ of $\tau$. We denote by $v_1$ (respectively, $v_2$) the vertex of $t_1$ (respectively, $t_2$) that does not lie on $e$.

    \textbf{Case A: the parities of $v_1$ and $v_2$ are different.}

    Recall from Remark \ref{rmk_parity_extr_even_sep_edge} that the extremities of $e$ have parity $(0,0)$. Moreover, the parity of the middle $m$ of $e$ is different from $(0,0)$ and from the parities of $v_1$ and $v_2$. Otherwise, $e$ would not be of integer length $2$ or $t_1$ or $t_2$ would contain integer points in its interior. Hence the parity of $m$ is the sum of the parities of $v_1$ and $v_2$.

    Using considerations of linear algebra over $\Z /2 \Z$ as in the proof of Lemma \ref{lem_linear_algebra}, one sees that there is
    \begin{itemize}
        \item exactly one quadrant $O_{all}$ in which the $O_{all}$-copies of $v_1$ and $v_2$ bear the same sign as the $O_{all}$-copies of the extremities of $e$;
        \item exactly one quadrant $O_{v_2}$ such that the $O_{v_2}$-copy of $v_1$ bears the sign opposite to the sign of the $O_{v_2}$-copies of $v_2$ and the extremities of $e$;
        \item exactly one quadrant $O_{v_1}$ such that the $O_{v_1}$-copy of $v_2$ bears the sign opposite to the sign of the $O_{v_1}$-copies of $v_1$ and the extremities of $e$;
        \item exactly one quadrant $O_{none}$ such that the $O_{none}$-copies of $v_1$ and $v_2$ bear the sign opposite to the sign of the $O_{none}$-copies of the extremities of $e$.
    \end{itemize}
    Without loss of generality, we assume that $O_{all}$ is the positive quadrant. If $m$ is given a sign $\sigma'(m)$, then the $O_{none}$-copy of $m$ has the same sign as $m$. Indeed, if we denote by $\overline m$ (respectively, $\overline v_1$ and $\overline v_2$) the parity of $m$ (respectively, $v_1$ and $v_2$), then the sign of the $O_{none}$-copy of $m$ is given by 
    \begin{align*}
        \sigma'(m) + \overline m \cdot O_{none} &= \sigma'(m) + \overline v_1 \cdot O_{none} + \overline v_2 \cdot O_{none}\\
        &= \sigma'(m) +1 +1\\
        &= \sigma'(m).
    \end{align*}
    Hence, subdividing $t_1$ (respectively, $t_2$) using the edge whose extremities are $m$ and $v_1$ (respectively, $v_2$) and assigning to $m$ the same sign as the extremities of $e$ does not change the isotopy type of the patchworked curve. An example of such a subdivision is illustrated on Figure \ref{figure_case_a_main_thm}.

    \textbf{Case B: the parities of $v_1$ and $v_2$ are the same and these vertices have opposite signs.}

    This implies that for any quadrant $O$, the $O$-copies of $v_1$ and $v_2$ bear opposite signs. Hence, subdividing $t_1$ (respectively, $t_2$) using the edge whose extremities are $v_1$ (respectively, $v_2$) and the middle of $e$ and assigning any sign to the middle of $e$ does not change the isotopy type of the patchworked curve.

    \textbf{Case C: the parities of $v_1$ and $v_2$ are the same and these vertices have the same sign.}
    
    The edge $e$ separates $\Delta_d$ in two polygons $Z_1$ and $Z_2$. 
    Without loss of generality, we can assume that $Z_1 \setminus e$ contains only one of the points $(0,0)$, $(d,0)$, $(0,d)$. Choose a quadrant $O$. Consider the sign distribution $\sigma^O$ on the vertices of $\tau$ that is obtained by putting $\sigma^O(v) = \sigma^*(O(v))$ if $v$ lies in $Z_1$ and $\sigma^O(v) = \sigma(v)$ otherwise.

    Consider the patchworked curves $\widetilde \Gamma$ and $\widetilde \Gamma'$ obtained respectively from the data $(\tau, \sigma)$ and $(\tau, \sigma^O)$. The union of the symmetric copies of $Z_1 \setminus e$ is homeomorphic to an open disk and the intersection of $\widetilde \Gamma$ with this disk is a union of connected components of $\widetilde \Gamma$. The intersection of $\widetilde \Gamma'$ with the union of the symmetric copies of $Z_1 \setminus e$ is the image under a composition of reflections with respect to coordinate axes of the intersection of $\widetilde \Gamma$ with the union of the symmetric copies of $Z_1 \setminus e$. Hence, $\widetilde \Gamma$ and $\widetilde \Gamma'$ have the same isotopy type.

    We can choose the quadrant $O$ used to define $\sigma^O$ such that $\sigma^O (v_1) \neq \sigma^O(v_2)$. We can then use the arguments of Case B to subdivide the edge $e$ and the adjacent triangles.

    Using the arguments of Cases A, B and C above finitely many times allows one to obtain a primitive triangulation $\tau_{prim}$ and a distribution of signs $\sigma_{prim}$ such that the curves obtained by combinatorial patchworking from the data $(\tau, \sigma)$ and $(\tau_{prim}, \sigma_{prim})$ have the same isotopy type.
\end{proof}

